\documentclass[11pt,reqno,a4paper]{amsart}
\usepackage[T1]{fontenc}
\usepackage{lmodern,amssymb}
\usepackage{microtype}
\usepackage[a4paper,textwidth=153mm,textheight=233mm,centering,headsep=7mm]{geometry}
\usepackage[hidelinks,bookmarksnumbered=true]{hyperref}

\hypersetup{pdftitle={On the Dupuis--Wagon conjecture for vertex-transitive graphs},
  pdfsubject={Prescribed Hamilton paths in dense and almost all vertex-transitive graphs}}
\allowdisplaybreaks[1]
\newtheorem{theorem}{Theorem}[section]
\newtheorem{conjecture}[theorem]{Conjecture}
\newtheorem{lemma}[theorem]{Lemma}
\numberwithin{equation}{section}
\DeclareMathOperator{\Aut}{Aut}
\DeclareMathOperator{\Cay}{Cay}
\DeclareMathOperator{\Fix}{Fix}
\newcommand{\U}{\mathcal U}
\newcommand{\C}{\mathcal C}
\newcommand{\B}{\mathcal B}
\newcommand{\K}{\mathcal K}
\newcommand{\HC}{\mathcal{HC}}
\newcommand{\La}{\mathcal L}
\newcommand{\Bcon}{\mathcal B^{\mathrm{con}}}
\newcommand{\Op}{\mathcal O}

\title[On the Dupuis--Wagon conjecture]{On the Dupuis--Wagon conjecture\\
  for vertex-transitive graphs}

\author[Hao Li]{Hao Li}
\author{Yaqi Han$^{*}$}

\dedicatory{%
  \normalfont\small
  School of Mathematics, Renmin University of China\\[2pt]
  \href{mailto:hlimath@ruc.edu.cn}{\nolinkurl{hlimath@ruc.edu.cn}}
  \qquad
  \href{mailto:hanyaqi@ruc.edu.cn}{\nolinkurl{hanyaqi@ruc.edu.cn}}%
}

\thanks{$^{*}$Corresponding author.}

\date{}
\subjclass[2020]{Primary 05C45, 05C25. Secondary 05C30, 05C80}
\keywords{Vertex-transitive graph, Hamilton-connectedness, Hamilton-laceability,
  Cayley graph, spanning paths}

\begin{document}
\begin{abstract}
We prove an asymptotic version of the Dupuis--Wagon conjecture.
Almost all vertex-transitive graphs are Hamilton-connected, and
almost all bipartite vertex-transitive graphs of even order are
Hamilton-laceable. Counting isomorphism classes of order $n$, we
bound the exceptional proportions by $2^{-n/24+o(n)}$ and
$2^{-n/8+o(n)}$, respectively. We also show that almost all
bipartite vertex-transitive graphs of even order are connected
Cayley graphs. For fixed $\alpha>0$ and a fixed positive integer
$p$, we prove that in every sufficiently large connected
vertex-transitive graph of order $n$ and valency at least
$\alpha n$, any $p$ disjoint pairs of vertices can be joined
by vertex-disjoint paths covering the graph, provided that
in the bipartite case each pair meets both parts.
\end{abstract}
\maketitle

\section{Introduction}\label{sec:introduction}

All graphs considered here are finite, simple and undirected.
We also use an auxiliary digraph in Section~\ref{sec:dense}.
A \emph{Hamilton path} is a spanning path,
and a \emph{Hamilton cycle} is a spanning cycle. A graph is
\emph{Hamiltonian} if it contains a Hamilton cycle.
A graph is \emph{Hamilton-connected} if any two distinct vertices
are joined by a Hamilton path. A connected bipartite graph with
bipartition $(A,B)$ is \emph{Hamilton-laceable} if there is a Hamilton
path from $x$ to $y$ for every $x\in A$ and $y\in B$.
We call a connected graph \emph{$H^*$-connected} if it is
Hamilton-laceable when it is bipartite and Hamilton-connected otherwise.
Every $H^*$-connected graph of order at least three is Hamiltonian.
Indeed, for any edge $xy$, a Hamilton path from $x$ to $y$ avoids $xy$,
so adding $xy$ to the path yields a Hamilton cycle.

A graph is \emph{vertex-transitive} if its automorphism group acts
transitively on its vertices. In 1969, Lov\'asz~\cite{Lovasz1970}
posed the problem now known as the \emph{Lov\'asz conjecture}, which
asserts that every connected vertex-transitive graph has a Hamilton
path. In 1978, Thomassen conjectured that all but finitely many
connected vertex-transitive graphs have a Hamilton cycle
(see~\cite[Conjecture~1]{BaratKriesell2010}).

If a vertex-transitive graph has a Hamilton path, an automorphism
can map its initial vertex to any prescribed vertex. It is natural
to ask when both endpoints can be prescribed. In a Hamiltonian
bipartite graph, the two parts have equal size, so every Hamilton
path has its endpoints in opposite parts. In 2015, Dupuis and
Wagon~\cite[Questions~4.1 and~4.3]{DupuisWagon2015} posed two
questions concerning Hamilton-laceability and Hamilton-connectedness,
respectively. We combine the vertex-transitive cases of these
questions into the following conjecture.

\begin{conjecture}[Dupuis--Wagon]\label{conj:Dupuis-Wagon}
Every Hamiltonian vertex-transitive graph is $H^*$-connected, with the
sole exceptions of the cycles $C_n$ for $n\ge 5$ and the dodecahedral graph.
\end{conjecture}

Su and Xia~\cite{SuXia2026} proved that almost all
vertex-transitive graphs are Cayley graphs. Han, Yang and
Zhou~\cite{HanYangZhou2026} used this result to prove that
almost all vertex-transitive graphs are Hamiltonian.
We study the corresponding question for Hamilton paths
with prescribed endpoints.

Let $\U_n$ be the set of isomorphism classes of vertex-transitive
graphs of order $n$, including disconnected graphs. Write
$\mathcal H_n^*$ and $\HC_n$ for the subsets of $\U_n$ consisting
of the $H^*$-connected and the Hamilton-connected classes,
respectively. For even $n$, let $\B_n$ denote the bipartite
classes in $\U_n$ and $\La_n$ the Hamilton-laceable classes in
$\B_n$. Each isomorphism class has weight one. All limits
involving $\B_n$ are taken through even integers.

Our first result gives a counting version of
Conjecture~\ref{conj:Dupuis-Wagon}.

\begin{theorem}\label{thm:hstar}
Almost all vertex-transitive graphs are $H^*$-connected.
More precisely, as $n\to\infty$,
\[
    \frac{|\U_n\setminus\mathcal H_n^*|}{|\U_n|}
    \le 2^{-n/24+o(n)}.
\]
\end{theorem}

Since every $H^*$-connected graph of order at least three is
Hamiltonian, Theorem~\ref{thm:hstar} strengthens the result of
Han, Yang and Zhou~\cite[Theorem~1]{HanYangZhou2026}.

The same bound holds for the stronger property of
Hamilton-connectedness.

\begin{theorem}\label{thm:main1}
Almost all vertex-transitive graphs are Hamilton-connected.
More precisely, as $n\to\infty$,
\[
    \frac{|\U_n\setminus\HC_n|}{|\U_n|}
    \le 2^{-n/24+o(n)}.
\]
\end{theorem}

No bipartite graph of order at least three is Hamilton-connected.
Thus Theorem~\ref{thm:main1} implies that $|\B_n|/|\U_n|\to0$.
Neither of the preceding estimates controls the proportion of
Hamilton-laceable classes \emph{within} $\B_n$. Our next result
addresses this question.

\begin{theorem}\label{thm:main2}
Almost all bipartite vertex-transitive graphs of even order are
Hamilton-laceable. More precisely, as $n\to\infty$ through even integers,
\[
    \frac{|\B_n\setminus\La_n|}{|\B_n|}
    \le 2^{-n/8+o(n)}.
\]
The same bound holds if we restrict the count to connected graphs.
\end{theorem}

To prove Theorem~\ref{thm:main2}, we establish a bipartite analogue
of the enumeration theorem of Su and Xia~\cite{SuXia2026}.

For even $n$, let $\Bcon_n$ be the set of isomorphism classes of
connected bipartite vertex-transitive graphs of order $n$, and let
$\K_n$ be the set of isomorphism classes of connected bipartite
Cayley graphs of order $n$. Then $\K_n\subseteq\Bcon_n\subseteq\B_n$.

\begin{theorem}\label{thm:enum}
Almost all bipartite vertex-transitive graphs of even order are
connected Cayley graphs. More precisely, as $n\to\infty$ through
even integers,
\[
 \frac{|\B_n\setminus\K_n|}{|\B_n|}\le 2^{-n/8+o(n)}.
\]
Moreover,
\[
\begin{aligned}
 |\B_n|                     &= 2^{n/2+o(n)},    &
 |\K_n|                     &= 2^{n/2+o(n)},\\
 |\Bcon_n\setminus\K_n|      &\le 2^{3n/8+o(n)}, &
 |\B_n\setminus\Bcon_n|      &\le 2^{n/4+o(n)}.
\end{aligned}
\]
\end{theorem}

In Section~\ref{sec:dense}, we establish a key result on dense
vertex-transitive graphs. In Section~\ref{sec:count}, we combine
this result with counting arguments to prove our main theorems.


\section{Hamilton paths with prescribed endpoints in dense graphs}\label{sec:dense}

Christofides, Hladk\'y and M\'ath\'e~\cite[Theorem~2]{CHM2014}
proved that every sufficiently large connected vertex-transitive graph
of linear valency contains a Hamilton cycle. Our next result strengthens
their conclusion.

\begin{theorem}\label{thm:dense}
For every $\alpha>0$, there exists $n_0=n_0(\alpha)$ such that every connected
vertex-transitive graph of order $n\ge n_0$ and valency at least
$\alpha n$ is $H^*$-connected.
\end{theorem}

For a positive integer $k$, a \emph{spanning system of paths}
for $(x_1,y_1),\ldots,(x_k,y_k)$ of a graph consists of vertex-disjoint
paths $P_1,\ldots,P_k$ covering all vertices, where $P_i$ joins
$x_i$ to $y_i$. Here, all $2k$ endpoints must be distinct.
A pair $(x,y)$ of
distinct vertices of a connected graph $G$ is \emph{admissible}
if $G$ is nonbipartite or if $G$ is bipartite and $x$ and $y$
lie in opposite parts of its bipartition.

Instead of prove Theorem \ref{thm:dense}, we prove the following stronger result.

\begin{theorem}\label{thm:fixed}
For every $\alpha>0$ and every positive integer $p$, there is an
$n_0=n_0(\alpha,p)$ with the following property. Let $\Gamma$ be a
connected vertex-transitive graph of order $n\ge n_0$ and valency at
least $\alpha n$. For each $1\le k\le p$, every list of $k$ admissible
pairs with distinct endpoints admits a spanning system of paths.
\end{theorem}

A graph $G$ is \emph{$t$-iron} if, for every
$X\subseteq V(G)$ with $|X|\le t$ and every
$F\subseteq E(G)$ such that each vertex of $G$ is
incident with at most $t$ edges of $F$, the graph
$G-X-F$ is connected.  A graph of order $m$
is \emph{$\varepsilon$-close to bipartite} if deleting fewer than
$\varepsilon m^2$ edges makes it bipartite. Otherwise it is
\emph{$\varepsilon$-far from bipartite}.

A partition $\mathcal{P}=\{V_1,\ldots,V_r\}$
of $V(G)$ is \emph{$\Aut(G)$-invariant} if every automorphism of
$G$ permutes the members of $\mathcal{P}$. Equivalently, for every
$g\in\Aut(G)$ and every $i\in\{1,\ldots,r\}$, there exists
$j\in\{1,\ldots,r\}$ such that $g(V_i)=V_j$.
The members of $\mathcal{P}$ are called \emph{blocks}.
If $G$ is vertex-transitive and $\mathcal{P}$ is
$\Aut(G)$-invariant, then the subgraphs induced by the blocks
are pairwise isomorphic and vertex-transitive. Indeed, for any
$u\in V_i$ and $v\in V_j$, there is an automorphism of $G$
mapping $u$ to $v$. Such an automorphism maps $V_i$ onto $V_j$.
Taking $i=j$ also gives the vertex-transitivity of $G[V_i]$.

Let $\mathcal{X}$ be a partition of $V(G)$ into sets called
\emph{cells}, where each block is either a single cell or the
disjoint union of two cells of equal size. For each cell $X$,
let $X^*=X$ if $X$ is itself a block, and let $X^*$ be the other
cell in its block otherwise.

We recall two definitions due to Christofides, Hladk\'y and
M\'ath\'e~\cite[p.~37]{CHM2014}. Let $\ell$ be a positive integer
and let $U\subseteq V(G)$. We say that $G$ is
\emph{$\ell$-pathitionable with exceptional set $U$} if, for
every $1\le s\le\ell$, any $s$ pairs
$(a_1,b_1),\ldots,(a_s,b_s)$ of vertices in $V(G)\setminus U$
with all $2s$ endpoints distinct admit a spanning system of
paths in $G$.
Given a partition $\{A,B\}$ of $V(G)$, we say that $G$ is
\emph{$\ell$-bipathitionable with exceptional set $U$} with
respect to $\{A,B\}$ if the same conclusion holds whenever
the set $W=\{a_1,b_1,\ldots,a_s,b_s\}$ of endpoints satisfies
\[
    |W\cap A|=|W\cap B|=s.
\]
In both definitions the paths together cover all of $V(G)$,
including the vertices in $U$.

Let $\Gamma$ be a vertex-transitive graph and let
$\mathcal{P}=\{V_1,\ldots,V_r\}$ be an $\Aut(\Gamma)$-invariant
partition of $V(\Gamma)$ into blocks. Let $\mathcal{X}$ be a
partition of $V(\Gamma)$ into cells as above.
For a positive integer $\ell$, we call $(\mathcal{P},\mathcal{X})$
an \emph{$\ell$-good decomposition} of $\Gamma$ if the following
conditions hold.
\begin{enumerate}
\item[\textup{(a)}] Every $g\in\Aut(\Gamma)$ permutes the cells
and satisfies $g(X^*)=g(X)^*$ for every $X\in\mathcal{X}$.

\item[\textup{(b)}] For each $1\le i\le r$ and $1\le s\le\ell$,
let $(a_1,b_1),\ldots,(a_s,b_s)$ be $s$ pairs of vertices
in $V_i$ with all $2s$ endpoints distinct.
If $V_i$ consists of two cells, assume further that
$a_j$ and $b_j$ lie in different cells for every
$1\le j\le s$.
Then the pairs admit a spanning system of paths
in $\Gamma[V_i]$.
\end{enumerate}

We shall use the following four results of Christofides,
Hladk\'y and M\'ath\'e~\cite{CHM2014}.

\begin{theorem}[{\cite[Theorem~8]{CHM2014}}]
\label{thm:CHM8}
For every $\alpha>0$, there exist constants $\beta,R,N_0>0$
such that every vertex-transitive graph $\Gamma$ of order
$n>N_0$ and valency at least $\alpha n$ admits an
$\Aut(\Gamma)$-invariant partition
$\mathcal{P}=\{V_1,\ldots,V_r\}$ of $V(\Gamma)$ into $r<R$
blocks such that the induced subgraphs
$\Gamma[V_1],\ldots,\Gamma[V_r]$ are pairwise isomorphic,
vertex-transitive and $(\beta n)$-iron.
\end{theorem}

\begin{lemma}[{\cite[Lemma~16]{CHM2014}}]
\label{lem:CHM16}
Let $0<c<1/17$ and let $G$ be a $(cm)$-iron vertex-transitive
graph of order $m\ge 2$ that is $c^4$-close to bipartite.
Then $V(G)$ admits an $\Aut(G)$-invariant partition $\{A,B\}$
such that
\[
    |A|=|B| \qquad\text{and}\qquad
    \max\{\Delta(G[A]),\Delta(G[B])\}\le 6c^2m.
\]
\end{lemma}

\begin{theorem}[{\cite[Theorem~25]{CHM2014}}]
\label{thm:CHM25}
For all $\beta,\gamma>0$ and every positive integer $\ell$,
there exists a positive integer $N_1$ such that every
$(\beta m)$-iron vertex-transitive graph $G$ of order
$m\ge N_1$ that is $\beta$-far from bipartite is
$\ell$-pathitionable with an exceptional set $U\subseteq V(G)$
satisfying $|U|<\gamma m$.
\end{theorem}

\begin{theorem}[{\cite[Theorem~26]{CHM2014}}]
\label{thm:CHM26}
For every $0<c<1/17$, every $\gamma>0$ and every positive
integer $\ell$, there exists a positive integer $N_2\ge 2$ with
the following property. Let $G$ be a $(cm)$-iron vertex-transitive
graph of order $m\ge N_2$ that is $c^4$-close to bipartite,
and let $\{A,B\}$ be the partition of $V(G)$ given by
Lemma~\ref{lem:CHM16}. Then there exists a set $U\subseteq V(G)$
with $|U|<\gamma m$ such that $G$ is $\ell$-bipathitionable
with exceptional set $U$ with respect to $\{A,B\}$.
\end{theorem}
We now combine these results to obtain the decomposition needed
in the proof of Theorem~\ref{thm:fixed}.

\begin{lemma}\label{lem:blocks}
For every $\alpha>0$, there exists a positive integer
$r_0=r_0(\alpha)$ with the following property.
For every positive integer $\ell$, there exists a positive
integer $n_0=n_0(\alpha,\ell)$ such that every vertex-transitive
graph $\Gamma$ of order $n\ge n_0$ and valency at least $\alpha n$
admits an $\ell$-good decomposition into at most $r_0$ blocks.
\end{lemma}

\begin{proof}
Fix $\alpha>0$. Let $\beta,R,N_0$ be given by
Theorem~\ref{thm:CHM8} and set $r_0=\lceil R\rceil$.
Fix a positive integer $\ell$ and choose
\[
    0<c<\min\{\beta,1/17\},\qquad \gamma=\frac{1}{4\ell}.
\]
Let $N_1$ and $N_2$ be given by Theorems~\ref{thm:CHM25}
and~\ref{thm:CHM26} with parameters $(c^4,\gamma,\ell)$
and $(c,\gamma,\ell)$, respectively. Choose an integer
$n_0>\max\{N_0,r_0N_1,r_0N_2\}$.

Let $\Gamma$ be a vertex-transitive graph of order $n\ge n_0$ and valency at least $\alpha n$. By Theorem~\ref{thm:CHM8},
there is an $\Aut(\Gamma)$-invariant partition
$\mathcal{P}=\{V_1,\ldots,V_r\}$ with $r<R\le r_0$ such that
the graphs $\Gamma[V_i]$ are pairwise isomorphic, vertex-transitive
and $(\beta n)$-iron. Put $\Gamma_1=\Gamma[V_1]$ and $m=|V_1|=n/r$.
Since $r\le r_0$, we have
$m=n/r\ge n/r_0>\max\{N_1,N_2\}\ge 2$.
As $\beta n\ge cm\ge c^4m$, the graph $\Gamma_1$ is both
$(cm)$-iron and $(c^4m)$-iron.

We first partition $V_1$ into cells. We distinguish two cases.

\medskip
\noindent
\textbf{Case 1.} $\Gamma_1$ is $c^4$-far from bipartite.

Set $\mathcal{X}_1=\{V_1\}$. Since $\Gamma_1$ is $(c^4m)$-iron,
Theorem~\ref{thm:CHM25} implies that $\Gamma_1$ is $\ell$-pathitionable
with an exceptional set $U\subseteq V_1$ of size less than $\gamma m$.

\medskip
\noindent
\textbf{Case 2.} $\Gamma_1$ is $c^4$-close to bipartite.

Let $\mathcal{X}_1=\{A_1,B_1\}$ be the $\Aut(\Gamma_1)$-invariant
partition of $V_1$ into two equal parts given by
Lemma~\ref{lem:CHM16}. By Theorem~\ref{thm:CHM26}, there is a
set $U\subseteq V_1$ with $|U|<\gamma m$ such that $\Gamma_1$ is
$\ell$-bipathitionable with exceptional set $U$ with respect
to $\{A_1,B_1\}$.

\medskip

In both cases, $\mathcal{X}_1$ is $\Aut(\Gamma_1)$-invariant.
Since the graphs $\Gamma[V_1],\ldots,\Gamma[V_r]$ are
pairwise isomorphic, for each $1\le i\le r$, we may choose
an isomorphism
\[
    \varphi_i:\Gamma_1\longrightarrow\Gamma[V_i],
\]
where $\varphi_1$ is the identity map on $V_1$.
Let
\[
    \mathcal{X}_i
    =\{\varphi_i(X):X\in\mathcal{X}_1\}
    \qquad\text{and}\qquad
    \mathcal{X}=\bigcup_{i=1}^{r}\mathcal{X}_i.
\]
By construction, either $\mathcal{X}_i=\{V_i\}$ for all
$1\le i\le r$, or $\mathcal{X}_i=\{A_i,B_i\}$ for all
$1\le i\le r$, where
\[
    A_i=\varphi_i(A_1)\qquad\text{and}\qquad
    B_i=\varphi_i(B_1)
\]
in the latter case.

We claim that $(\mathcal{P},\mathcal{X})$ is an
$\ell$-good decomposition of $\Gamma$.

To verify condition~\textup{(a)}, let $g\in\Aut(\Gamma)$.
Since $\mathcal{P}$ is $\Aut(\Gamma)$-invariant, for each
$1\le i\le r$, there exists $1\le j\le r$ such that
$g(V_i)=V_j$.
As the restriction of $g$ to $V_i$ is an isomorphism
from $\Gamma[V_i]$ to $\Gamma[V_j]$, we have
\[
    h=\varphi_j^{-1}\circ(g|_{V_i})\circ\varphi_i
    \in\Aut(\Gamma_1).
\]
Then $(g|_{V_i})\circ\varphi_i=\varphi_j\circ h$. Since $\mathcal{X}_1$ is $\Aut(\Gamma_1)$-invariant,
we have $h(\mathcal{X}_1)=\mathcal{X}_1$. It follows that
\[
\begin{aligned}
    g(\mathcal{X}_i)
    &=g(\varphi_i(\mathcal{X}_1))\\
    &=\varphi_j(h(\mathcal{X}_1))\\
    &=\varphi_j(\mathcal{X}_1)
     =\mathcal{X}_j.
\end{aligned}
\]
Thus $g$ permutes the cells of $\mathcal{X}$.

Furthermore, let $X\in\mathcal{X}_i$.
In Case~1, we have $X^*=X=V_i$, and hence
\[
    g(X^*)=g(X)=V_j=g(X)^*.
\]
In Case~2, we have $X^*=V_i\setminus X$, and hence
\[
    g(X^*)=g(V_i\setminus X)
    =V_j\setminus g(X)=g(X)^*.
\]
This proves condition~\textup{(a)}.

It remains to verify condition~\textup{(b)}.
By the construction of $\mathcal{X}$, it suffices to
consider the block $V_1$.
Let $1\le s\le\ell$ and let
$(a_1,b_1),\ldots,(a_s,b_s)$ be $s$ pairs of vertices
in $V_1$ satisfying the hypotheses of condition~\textup{(b)}.
Put
\[
    W=\{a_1,b_1,\ldots,a_s,b_s\}.
\]

Choose an automorphism $h\in\Aut(\Gamma_1)$ uniformly
at random. Since $\Gamma_1$ is vertex-transitive,
$h(v)$ is uniformly distributed over $V_1$ for every
$v\in V_1$. Consequently, by the union bound,
\[
\begin{aligned}
    \Pr\bigl(h(W)\cap U\ne\emptyset\bigr)
    &\le \sum_{v\in W}\Pr\bigl(h(v)\in U\bigr)\\
    &=\frac{2s|U|}{m}\\
    &<2s\gamma\le 2\ell\gamma=\frac12.
\end{aligned}
\]
Thus there exists an automorphism $h\in\Aut(\Gamma_1)$
such that $h(W)\cap U=\emptyset$.

In Case~1, the $\ell$-pathitionability of $\Gamma_1$ with
exceptional set $U$ implies that the pairs
$(h(a_1),h(b_1)),\ldots,(h(a_s),h(b_s))$ admit a spanning
system of paths in $\Gamma_1$.

In Case~2, the two endpoints of each pair $(a_j,b_j)$
lie in different cells. Since $h$ either preserves
both $A_1$ and $B_1$ or interchanges them, the same
holds for each pair $(h(a_j),h(b_j))$. Thus $h(W)$ contains
exactly $s$ vertices of each of $A_1$ and $B_1$.
The $\ell$-bipathitionability of $\Gamma_1$ with exceptional
set $U$ therefore gives a spanning system of paths for the
image pairs.

In either case, applying $h^{-1}$ to the resulting
paths yields a spanning system of paths in $\Gamma_1$
for the original pairs.
This proves condition~\textup{(b)} for $V_1$ and hence,
by the isomorphisms $\varphi_i$, for every block $V_i$.

Therefore, $(\mathcal{P},\mathcal{X})$ is an
$\ell$-good decomposition of $\Gamma$ into at most
$r_0$ blocks, as desired.
\end{proof}

Let $\Gamma$ be a vertex-transitive graph of order $n$ with an
$\ell$-good decomposition $(\mathcal P,\mathcal X)$, where
$\mathcal P=\{V_1,\ldots,V_r\}$. For each $v\in V(\Gamma)$,
let $X(v)$ denote the cell containing $v$. Put $q=|\mathcal X|$.
Since each block consists of one or two cells, we have $q\le 2r$.

Define a digraph $D$ with vertex set $\mathcal X$ by the rule
\begin{equation}\label{eq:arc}
    X\to Y \quad\Longleftrightarrow\quad
    X\ne Y \ \text{and there exists }uv\in E(\Gamma)
    \text{ with }u\in X^*,\ v\in Y.
\end{equation}
A visit to $X$ represents a path in the corresponding block
that starts in $X$ and ends in $X^*$. An arc $X\to Y$ thus
allows us to join the end of one such path to the start of the
next. If $Y=X^*$, the two visits are to the same block and
the connecting edge has both endpoints in $Y$.

\begin{lemma}\label{lem:walk}
Every weak component of $D$ is strongly connected.
If $\Gamma$ is connected and $(x,y)$ is an admissible pair,
then $D$ contains a directed walk from $X(x)$ to $X(y)^*$
that visits at least one cell of each block and has at most
$q(q-1)$ arcs.
\end{lemma}

\begin{proof}
By condition~\textup{(a)} in the definition of an $\ell$-good
decomposition, every $g\in\Aut(\Gamma)$ permutes the cells
and satisfies $g(X^*)=g(X)^*$. By~\eqref{eq:arc}, this
permutation is an automorphism of $D$.

For any two cells $X,Y\in\mathcal X$, choose $x\in X$
and $y\in Y$. Since $\Gamma$ is vertex-transitive, there
exists $g\in\Aut(\Gamma)$ such that $g(x)=y$.
As $g$ permutes the cells, we have $g(X)=Y$.
Hence $D$ is vertex-transitive.
It follows that all vertices of $D$ have the same outdegree
and the same indegree. Moreover, these two degrees are equal,
since the sum of the outdegrees equals the sum of the
indegrees.

Fix a vertex of $D$ and let $S$ be the set of vertices reachable
from it. No arc leaves $S$. Summing the degree equalities over
$S$, we see that no arc enters $S$ either. Thus $S$ is the
entire weak component of the chosen vertex. As the vertex was
arbitrary, every weak component is strongly connected.

Now suppose that $\Gamma$ is connected and $(x,y)$ is admissible.
There is an odd-length walk from $x$ to $y$ in $\Gamma$
that visits every block.
Indeed, if $\Gamma$ is bipartite, every $x$--$y$ path has odd
length. Otherwise, we can change the parity of an $x$--$y$ path
by first walking from $x$ to an odd cycle, traversing it once
and returning to $x$ along the reverse route. By inserting at
$x$ a closed walk that traverses each edge of a spanning tree
once in each direction, we may also ensure that the walk visits
every block without changing its parity.

Write the resulting walk as $v_0,\ldots,v_t$, where $v_0=x$,
$v_t=y$ and $t$ is odd. For $0\le j\le t$, put
\[
    Z_j=\begin{cases}
        X(v_j)   & \text{if $j$ is even},\\
        X(v_j)^* & \text{if $j$ is odd}.
    \end{cases}
\]

Consider $0\le j<t$ with $Z_j\ne Z_{j+1}$. If $j$ is even,
then $v_{j+1}\in Z_{j+1}^*$ and $v_j\in Z_j$, so
$Z_{j+1}\to Z_j$ by~\eqref{eq:arc}. If $j$ is odd, then
$v_j\in Z_j^*$ and $v_{j+1}\in Z_{j+1}$, so $Z_j\to Z_{j+1}$.
Thus all the $Z_j$ lie in a single weak component $C$ of $D$.
In particular, $C$ contains $Z_0=X(x)$ and $Z_t=X(y)^*$.
Since $Z_j$ lies in the same block as $v_j$, the component
$C$ contains a cell of every block.

List the vertices of $C$ as $Y_1,\ldots,Y_d$ with $Y_1=X(x)$,
and put $Y_{d+1}=X(y)^*$. Since $C$ is strongly connected,
for each $1\le j\le d$ we can join $Y_j$ to $Y_{j+1}$ by a
directed path of length at most $d-1$, allowing a path of
length zero when the two vertices coincide. Concatenating
these paths gives the desired directed walk, with at most
$d(d-1)\le q(q-1)$ arcs.
\end{proof}

\begin{lemma}\label{lem:bridges}
Let $X\to Y$ be an arc of $D$ and let $F\subseteq V(\Gamma)$
satisfy $2q^2|F|<n$. Then there exists an edge $uv\in E(\Gamma)$
such that $u\in X^*\setminus F$ and $v\in Y\setminus F$.
\end{lemma}

\begin{proof}
By~\eqref{eq:arc}, there exists an edge $u_0v_0\in E(\Gamma)$
with $u_0\in X^*$ and $v_0\in Y$.
Choose $g\in\Aut(\Gamma)$ uniformly at random.
Since every automorphism of $\Gamma$ permutes the cells,
$\Aut(\Gamma)$ acts on $\mathcal X\times\mathcal X$
by $g(A,B)=(g(A),g(B))$.
Let
\[
    \Omega=
    \{(h(X^*),h(Y)):h\in\Aut(\Gamma)\}
\]
be the orbit of $(X^*,Y)$ under this action.
Clearly, $|\Omega|\le|\mathcal X|^2=q^2$.
By the orbit--stabilizer theorem, we have
\[
    \Pr\bigl(g(X^*)=X^*,\ g(Y)=Y\bigr)=\frac{1}{|\Omega|}\ge \frac{1}{q^2}.
\]

By vertex-transitivity, each of $g(u_0)$ and $g(v_0)$ is
uniformly distributed over $V(\Gamma)$. Thus
\[
    \Pr\bigl(g(u_0)\in F\ \text{or}\ g(v_0)\in F\bigr)
    \le \frac{2|F|}{n}<\frac{1}{q^2}.
\]
Consequently, some $g$ fixes both $X^*$ and $Y$ setwise and
maps both endpoints outside $F$. The edge $g(u_0)g(v_0)$
has the required properties. The same argument applies when
$X^*=Y$.
\end{proof}

\begin{proof}[Proof of Theorem~\ref{thm:fixed}]
Fix $\alpha>0$ and a positive integer $p$. Let $r_0=r_0(\alpha)$
be given by Lemma~\ref{lem:blocks} and put
\[
    q_0=2r_0 \qquad\text{and}\qquad \ell=p(q_0^2+1).
\]
Choose an integer $n_0>4q_0^2\ell$ sufficiently large for
Lemma~\ref{lem:blocks} to apply with parameters $\alpha$ and $\ell$. Since $r_0$ depends only on $\alpha$, the
choice of $n_0$ depends only on $\alpha$ and $p$.

Let $\Gamma$ be a connected vertex-transitive graph of order
$n\ge n_0$ and valency at least $\alpha n$. By
Lemma~\ref{lem:blocks}, $\Gamma$ admits an $\ell$-good decomposition
$(\mathcal P,\mathcal X)$, where $\mathcal P=\{V_1,\ldots,V_r\}$
and $r\le r_0$. Let $D$ be the auxiliary digraph defined
by~\eqref{eq:arc}. Then
\[
    q=|\mathcal X|\le 2r\le q_0.
\]

Fix $1\le k\le p$ and let $(x_1,y_1),\ldots,(x_k,y_k)$ be
$k$ admissible pairs of vertices of $\Gamma$ with all $2k$
endpoints distinct. For each $1\le i\le k$, Lemma~\ref{lem:walk}
gives a directed walk
\[
    W_i=(X_{i,0},X_{i,1},\ldots,X_{i,h_i})
\]
in $D$ that visits at least one cell of every block, where
\[
    X_{i,0}=X(x_i),\qquad X_{i,h_i}=X(y_i)^*,
    \qquad h_i\le q(q-1).
\]
We count each occurrence of a cell as a separate visit, even if
the same cell occurs several times on the same walk. Thus the
total number of visits is
\[
    \sum_{i=1}^k(h_i+1)
    \le k\bigl(q(q-1)+1\bigr)
    \le p(q_0^2+1)=\ell.
\]

For each visit to $X_{i,j}$, we shall specify two vertices
$a_{i,j}\in X_{i,j}$ and $b_{i,j}\in X_{i,j}^*$.
First set
\[
    a_{i,0}=x_i \qquad\text{and}\qquad b_{i,h_i}=y_i
    \qquad (1\le i\le k).
\]
These choices are valid since $X_{i,0}=X(x_i)$ and
$X_{i,h_i}^*=X(y_i)$. If $h_i=0$, the only pair associated
with $W_i$ is already specified.

For each occurrence of an arc $X_{i,j}\to X_{i,j+1}$ on
one of the walks, choose an edge
\[
    b_{i,j}a_{i,j+1}\in E(\Gamma)
    \qquad\text{with}\qquad
    b_{i,j}\in X_{i,j}^*,\quad a_{i,j+1}\in X_{i,j+1}.
\]
We choose these edges successively over all $k$ walks. At each
step, let $F$ consist of the $2k$ prescribed endpoints and the
endpoints of all previously chosen edges. Since
\[
    |F|\le 2k+2\sum_{i=1}^k h_i
    =2\sum_{i=1}^k(h_i+1)\le 2\ell,
\]
we have
\[
    2q^2|F|\le 4q_0^2\ell<n.
\]
Lemma~\ref{lem:bridges} therefore gives the required edge with
both endpoints outside $F$. This also applies when
$X_{i,j}^*=X_{i,j+1}$, in which case both endpoints of the
edge lie in the same cell. At the end of this process all the
vertices $a_{i,j}$ and $b_{i,j}$ are distinct.

Fix a block $V_\nu$ and let
\[
    I_\nu=\{(i,j):1\le i\le k,\ 0\le j\le h_i,\ X_{i,j}\subseteq V_\nu\}.
\]
Since every walk visits $V_\nu$ and there are at most $\ell$
visits in total, we have $1\le |I_\nu|\le\ell$. For each
$(i,j)\in I_\nu$, both $a_{i,j}$ and $b_{i,j}$ belong to
$V_\nu$. If $V_\nu$ consists of two cells, then $X_{i,j}$
and $X_{i,j}^*$ are precisely these two cells, so $a_{i,j}$
and $b_{i,j}$ lie in different cells.

We may therefore apply condition~\textup{(b)} in the definition
of an $\ell$-good decomposition to the entire list of pairs
\[
    (a_{i,j},b_{i,j}),\qquad (i,j)\in I_\nu.
\]
This gives pairwise vertex-disjoint paths $P_{i,j}$ in
$\Gamma[V_\nu]$ that together cover $V_\nu$, where $P_{i,j}$
joins $a_{i,j}$ to $b_{i,j}$. Repeating this for every block,
we obtain a collection of pairwise vertex-disjoint paths
covering $V(\Gamma)$.

For each $i$, traverse the paths $P_{i,0},\ldots,P_{i,h_i}$
in this order. Traverse $P_{i,j}$ from $a_{i,j}$ to $b_{i,j}$
and, whenever $j<h_i$, use the edge $b_{i,j}a_{i,j+1}$
to reach the initial vertex of $P_{i,j+1}$.
Distinct visits to the same block correspond to distinct
vertex-disjoint paths in that block. Thus the concatenation
is a path from $x_i$ to $y_i$, even when $W_i$ visits a block
more than once. Since each local path is used exactly once,
the resulting $k$ paths are pairwise vertex-disjoint and
together cover $V(\Gamma)$.
\end{proof}

\begin{proof}[Proof of Theorem~\ref{thm:dense}]
Apply Theorem~\ref{thm:fixed} with $p=1$. The single path
joining any admissible pair covers all vertices of $\Gamma$.
This is precisely $H^*$-connectedness.
\end{proof}


\section{Hamilton paths in almost all vertex-transitive graphs}
\label{sec:count}

Let $\C_n$ denote the set of isomorphism classes of Cayley graphs
of order $n$. For a finite group $G$ with identity $1$ and an
inverse-closed set $S\subseteq G\setminus\{1\}$, the Cayley graph
$\Cay(G,S)$ has vertex set $G$ and edges $\{x,xs\}$ for $x\in G$
and $s\in S$. Its valency is $|S|$. We write $\log$ for the
base-two logarithm and $\ln$ for the natural logarithm.

In counting Cayley graphs, we shall sum over the
isomorphism classes of groups of order $n$.
Let $g(n)$ denote the number of such classes.
For $n\ge 2$, write
\[
    n=p_1^{a_1}p_2^{a_2}\cdots p_k^{a_k},
\]
where $p_1,\ldots,p_k$ are distinct primes, and put
\[
    \mu(n)=\max_{1\le i\le k}a_i\le\log n.
\]
Pyber~\cite{Pyber1993} proved that
\[
    g(n)\le
    n^{\frac{2}{27}\mu(n)^2+O(\mu(n)^{5/3})}.
\]
Consequently, as $n\to\infty$,
\begin{equation}\label{eq:groups}
    g(n)=2^{O((\log n)^3)}=2^{o(n)}.
\end{equation}

\begin{lemma}[{\cite[Theorem~1.1 and Lemma~6.3]{SuXia2026}}]
\label{lem:SuXia}
As $n\to\infty$, we have
\begin{equation}\label{eq:noncay}
    \frac{|\U_n\setminus\C_n|}{|\U_n|}
    \le 2^{-n/24+o(n)}
    \qquad\text{and}\qquad
    |\C_n|\ge
    \begin{cases}
        2^{n/2-o(n)}  & \text{if $n$ is odd},\\
        2^{3n/4-o(n)} & \text{if $n$ is even}.
    \end{cases}
\end{equation}
\end{lemma}

\begin{lemma}[{\cite[proof of Proposition~7]{HanYangZhou2026}}]
\label{lem:HYZdisc}
Let $\C_n^{\mathrm{low}}$ and $\C_n^{\mathrm{disc}}$ denote
the subsets of $\C_n$ consisting of graphs of valency less
than $n/16$ and of disconnected graphs, respectively.
Then, as $n\to\infty$,
\[
    |\C_n^{\mathrm{low}}|
    \le 2^{\left(1-\frac{49}{128\ln 2}\right)n+o(n)}
    \qquad\text{and}\qquad
    |\C_n^{\mathrm{disc}}|\le
    \begin{cases}
        2^{n/3+o(n)} & \text{if $n$ is odd},\\
        2^{n/2+o(n)} & \text{if $n$ is even}.
    \end{cases}
\]
\end{lemma}

\begin{proof}[Proof of Theorem~\ref{thm:hstar}]
Every Cayley graph is vertex-transitive. By Theorem~\ref{thm:dense}
with $\alpha=1/16$, for all sufficiently large $n$ we have
\[
    \C_n\setminus\mathcal H_n^*
    \subseteq\C_n^{\mathrm{low}}\cup\C_n^{\mathrm{disc}}.
\]
Since $1-49/(128\ln 2)<11/24$, Lemma~\ref{lem:HYZdisc}
and~\eqref{eq:noncay} give
\[
    \frac{|\C_n^{\mathrm{low}}|}{|\C_n|}\le 2^{-n/24+o(n)}
    \qquad\text{and}\qquad
    \frac{|\C_n^{\mathrm{disc}}|}{|\C_n|}\le 2^{-n/6+o(n)}.
\]
For the second inequality the exponents are $1/3-1/2=-1/6$
for odd $n$ and $1/2-3/4=-1/4$ for even $n$.
Thus, by Lemma~\ref{lem:SuXia},
\[
    \frac{|\U_n\setminus\mathcal H_n^*|}{|\U_n|}
    \le \frac{|\U_n\setminus\C_n|}{|\U_n|}
       +\frac{|\C_n\setminus\mathcal H_n^*|}{|\C_n|}
    \le 2^{-n/24+o(n)}.\qedhere
\]
\end{proof}

\begin{proof}[Proof of Theorem~\ref{thm:main1}]
For $n\ge 3$, every graph in
$\mathcal H_n^*\setminus\HC_n$ is connected and bipartite,
and hence has even order by regularity.
Thus, if $n$ is odd, the result follows immediately
from Theorem~\ref{thm:hstar}.

Suppose now that $n$ is even. Since every connected
bipartite vertex-transitive graph is either a non-Cayley
graph or a connected bipartite Cayley graph, we have
\[
    \U_n\setminus\HC_n
    \subseteq
    (\U_n\setminus\mathcal H_n^*)
    \cup(\U_n\setminus\C_n)
    \cup\K_n.
\]
By Theorem~\ref{thm:hstar} and
Lemma~\ref{lem:SuXia}, it remains to estimate
$|\K_n|/|\U_n|$.

Let $\Cay(G,S)$ be a connected bipartite Cayley graph
with bipartition $(A,B)$, where $1\in A$.
Since left translations are automorphisms of $\Cay(G,S)$
and the bipartition is unique up to interchange,
every left translation either preserves both parts
or interchanges them.
Since left translation by $g$ maps $1$ to $g$, it preserves
both parts if and only if $g\in A$. Thus the kernel $H$ of
this action is precisely $A$. The action is transitive on the
two parts, and all neighbours of $1$ lie in $B$. Hence
\begin{equation}\label{eq:coset}
    [G:H]=2,\qquad S\subseteq G\setminus H.
\end{equation}

Every subgroup of index two in $G$ is normal and hence is
the kernel of a nontrivial homomorphism from $G$ to $\mathbb Z_2$.
If $G$ is generated by $d$ elements, then each such homomorphism
is uniquely determined by the images of these generators.
Since each generator has two possible images and the trivial
homomorphism is excluded, there are at most $2^d-1$ subgroups
of index two in $G$.

Starting with the trivial subgroup, we successively adjoin
an element outside the current subgroup until $G$ is generated.
By Lagrange's theorem, the order of the generated subgroup
at least doubles at each step. Thus $G$ can be generated by
at most $\log n$ elements, and consequently there are at most
$2^{\log n}-1=n-1$ choices for $H$.

For each such $H$, there are at most $2^{n/2}$ choices
for $S$ by~\eqref{eq:coset}, since $|G\setminus H|=n/2$.
It follows from~\eqref{eq:groups} that
\begin{equation}\label{eq:Kupper}
    |\K_n|\le g(n)(n-1)2^{n/2}
    =2^{n/2+o(n)}.
\end{equation}

As $n$ is even, Lemma~\ref{lem:SuXia} gives
$|\U_n|\ge|\C_n|\ge 2^{3n/4-o(n)}$.
Consequently,
\[
    \frac{|\K_n|}{|\U_n|}
    \le \frac{2^{n/2+o(n)}}{2^{3n/4-o(n)}}
    =2^{-n/4+o(n)}.
\]
Combining this with Theorem~\ref{thm:hstar}
and Lemma~\ref{lem:SuXia}, we obtain
\begin{align*}
    \frac{|\U_n\setminus\HC_n|}{|\U_n|}
    &\le
    \frac{|\U_n\setminus\mathcal H_n^*|}{|\U_n|}
    +\frac{|\U_n\setminus\C_n|}{|\U_n|}
    +\frac{|\K_n|}{|\U_n|}\\
    &\le 2^{-n/24+o(n)}+2^{-n/24+o(n)}
    +2^{-n/4+o(n)}\\
    &\le 2^{-n/24+o(n)}.\qedhere
\end{align*}
\end{proof}

We next prove Theorem~\ref{thm:enum} and then use it to
deduce Theorem~\ref{thm:main2}.

Following Su and Xia~\cite{SuXia2026}, let $r(P)$
be the number of orbits of a transitive group $P$ of degree $n$
on ordered pairs (its \emph{orbitals}), and let $d(P)$ be the
minimum size of a generating set. A transitive group is
\emph{minimally transitive} if no proper subgroup is transitive.

Morris and Spiga~\cite[Lemma~3.1]{MorrisSpiga2021}
and Su and Xia~\cite[Lemma~2.3(b)]{SuXia2026}
showed, respectively, that
\begin{equation}\label{eq:rank}
\begin{aligned}
    r(P)&\le 3n/4
    &&\text{if $P$ is nonregular},\\
    d(P)&\le\log n
    &&\text{if $P$ is minimally transitive}.
\end{aligned}
\end{equation}

Let $\Op(n)$ consist of the orbital partitions of minimally
transitive groups of degree $n$, up to relabelling of the
points. By~\cite[Proposition~6.1]{SuXia2026},
\begin{equation}\label{eq:orbitals}
    |\Op(n)|=2^{o(n)}.
\end{equation}
For each non-Cayley vertex-transitive graph choose a minimally
transitive subgroup of its automorphism group. It is nonregular,
since a regular subgroup would give a Cayley representation.
If we view each edge as two ordered pairs, the resulting set
of pairs is a union of orbitals. Relabelling the vertices to
identify two orbital partitions carries unions of orbitals to
unions of orbitals. Hence it suffices to count graphs preserved
by one such group for each orbital partition up to isomorphism.

\begin{proof}[Proof of Theorem~\ref{thm:enum}]
Let $n$ be even. Since $\K_n\subseteq\Bcon_n\subseteq\B_n$,
we have the disjoint union
\[
    \B_n
    =\K_n
    \mathbin{\dot\cup}(\Bcon_n\setminus\K_n)
    \mathbin{\dot\cup}(\B_n\setminus\Bcon_n).
\]

We first bound $|\Bcon_n\setminus\K_n|$. Fix one of the
nonregular minimally transitive groups $P$ chosen above.
In a connected bipartite graph $\Gamma$ preserved by $P$, the two parts
$A,B$ are the orbits of the index-two subgroup $K$ preserving
both parts. Indeed, the bipartition is unique up to interchange,
and any element of $P$ mapping a vertex to another in the same
part belongs to $K$. Thus each such subgroup determines the
bipartition. By the index-two subgroup count in the proof of
Theorem~\ref{thm:main1} and~\eqref{eq:rank}, there are at most
$2^{d(P)}-1\le n-1$ possible bipartitions.

Fix such a bipartition and let $a$ and $b$ count the $K$-orbits
on $A\times A$ and $A\times B$, respectively. By transitivity,
each $P$-orbit on ordered pairs meets $A\times V(\Gamma)$.
Its intersection with this set is a single $K$-orbit, since any
element of $P$ mapping a vertex of $A$ into $A$ belongs to $K$.
Hence $a+b=r(P)$.

For $g\in K$ let $\chi_A(g)=|\Fix_A(g)|$ be the number of
points of $A$ fixed by $g$, and define $\chi_B$ similarly.
For $s\in P\setminus K$ we have $\chi_B(g)=\chi_A(s^{-1}gs)$.
Since $K$ is normal in $P$, the sums of the squares of $\chi_A$
and $\chi_B$ over $K$ are equal. By the orbit-counting lemma
and the Cauchy--Schwarz inequality,
\[
    b=\frac1{|K|}\sum_{g\in K}\chi_A(g)\chi_B(g)
    \le \frac1{|K|}\sum_{g\in K}\chi_A(g)^2=a.
\]
Thus $b\le r(P)/2\le3n/8$ by~\eqref{eq:rank}.
Representing each edge by the ordered pair with first endpoint
in $A$, we see that the edge set is a union of $K$-orbits on
$A\times B$. There are at most $2^b$ choices for this union.
Summing over the bipartitions and using~\eqref{eq:orbitals}, we obtain
\[
    |\Bcon_n\setminus\K_n|
    \le(n-1)|\Op(n)|\,2^{3n/8}=2^{3n/8+o(n)}.
\]

For the lower bound on $|\K_n|$, put $m=n/2$ and let
$G=\langle r,s\mid r^m=s^2=1,\ srs=r^{-1}\rangle$ be the
dihedral group of order $2m$.
For $T\subseteq\mathbb Z_m$, the graph
$\Cay(G,\{r^is:i\in T\})$ is the cyclic Haar graph with edges
joining $r^j$ to $r^{j+i}s$ for $i\in T$. It is connected
whenever $0,1\in T$, since $s$ and $rs$ generate $G$.
By Gan, Spiga and
Xia~\cite[Theorem~1.2(b) of the preprint]{GanSpigaXia2025},
all but $o(2^m)$ choices of $T$ give graphs with automorphism
group of order $2m$, hence equal to the left regular group.

Any isomorphism $f$ between two such graphs can be composed
with a left translation to fix $1$. It then normalizes the left
regular group. Writing $L_g(x)=gx$, we have $fL_gf^{-1}=L_{f(g)}$
by evaluating at $1$. Thus $f(gx)=f(g)f(x)$, so $f$ is a group
automorphism taking one connection set to the other. Since $G$
has two generators, at most $|\Aut(G)|\le n^2$ choices of $T$
among these graphs give the same class.
There are $2^{m-2}$ choices with $0,1\in T$, so
$|\K_n|\ge (2^{m-2}-o(2^m))/n^2$. By~\eqref{eq:Kupper} and
the bound on the non-Cayley classes, both $|\K_n|$ and
$|\Bcon_n|$ are $2^{n/2+o(n)}$.

Finally, all components of a vertex-transitive graph are
isomorphic and vertex-transitive. A nontrivial connected
bipartite vertex-transitive graph has even order. Conversely,
the disjoint union of $n/j$ copies of any member of $\Bcon_j$
is vertex-transitive whenever $j$ divides $n$. Counting the
edgeless graph separately, we obtain
\[
    |\B_n\setminus\Bcon_n|
    =1+\sum_{\substack{j\mid n,\ 2\mid j\\2\le j\le n/2}}|\Bcon_j|
    \le 2^{n/4+o(n)}.
\]
Indeed, the sum has at most $n$ terms. Given $\varepsilon>0$,
each term with $j$ sufficiently large is at most
$2^{(1/2+\varepsilon)j}\le 2^{(1/4+\varepsilon/2)n}$,
and the remaining terms are bounded independently of $n$.
The disjoint union at the start of the proof now gives
$|\B_n|=2^{n/2+o(n)}$ and
\[
    \frac{|\B_n\setminus\K_n|}{|\B_n|}
    \le \frac{2^{3n/8+o(n)}+2^{n/4+o(n)}}{2^{n/2+o(n)}}
    \le 2^{-n/8+o(n)}.\qedhere
\]
\end{proof}

\begin{proof}[Proof of Theorem~\ref{thm:main2}]
Let $n$ be even and sufficiently large. Every graph in $\K_n$
is connected, bipartite and vertex-transitive. By
Theorem~\ref{thm:dense} with $\alpha=1/16$, such a graph is
Hamilton-laceable if its valency is at least $n/16$. Hence
$\K_n\setminus\La_n\subseteq\C_n^{\mathrm{low}}$.

We need a stronger estimate for $|\C_n^{\mathrm{low}}|$ than
the one in Lemma~\ref{lem:HYZdisc}. For each group $G$ of order
$n$, we bound the number of connection sets of size less than
$n/16$ by counting all subsets of $G$ of that size. Since
$16^{n-j}\ge 16^{15n/16}$ whenever $j<n/16$, the binomial theorem gives
\[
\begin{aligned}
    \sum_{0\le j<n/16}\binom{n}{j}
    &\le 16^{-15n/16}
    \sum_{j=0}^{n}\binom{n}{j}16^{n-j}\\
    &=\left(\frac{17}{16^{15/16}}\right)^n
    <2^{3n/8},
\end{aligned}
\]
where the last inequality follows from $17^8<2^{33}$.
Summing over the group isomorphism classes and using~\eqref{eq:groups},
we obtain
\[
    |\K_n\setminus\La_n|\le |\C_n^{\mathrm{low}}|
    \le g(n)2^{3n/8}
    =2^{3n/8+o(n)}.
\]

By Theorem~\ref{thm:enum}, we obtain
\[
\begin{aligned}
    \frac{|\B_n\setminus\La_n|}{|\B_n|}
    &\le
    \frac{|\B_n\setminus\K_n|}{|\B_n|}
    +\frac{|\K_n\setminus\La_n|}{|\B_n|}\\
    &\le 2^{-n/8+o(n)}
    +\frac{2^{3n/8+o(n)}}{2^{n/2+o(n)}}\\
    &\le 2^{-n/8+o(n)}.
\end{aligned}
\]
Finally, since $\La_n\subseteq\Bcon_n\subseteq\B_n$,
\[
    \frac{|\Bcon_n\setminus\La_n|}{|\Bcon_n|}
    =1-\frac{|\La_n|}{|\Bcon_n|}
    \le 1-\frac{|\La_n|}{|\B_n|}
    \le 2^{-n/8+o(n)}.\qedhere
\]
\end{proof}

\newpage
\section*{Concluding remarks}

The bounds in Theorems~\ref{thm:hstar} and~\ref{thm:main2}
remain valid if we restrict the counts to the Hamiltonian graphs
considered in Conjecture~\ref{conj:Dupuis-Wagon}. Indeed, for
$n\ge 3$, every $H^*$-connected graph is Hamiltonian. Thus this
restriction removes only exceptional classes and cannot increase
their proportion.

These estimates leave open the possibility of counterexamples
of arbitrarily large order. Theorem~\ref{thm:dense}, however,
shows that any sequence of counterexamples $\Gamma_i$ with
orders $n_i\to\infty$ and valencies $d_i$ must satisfy
$d_i/n_i\to 0$. Otherwise, there would be a fixed $\alpha>0$
such that $d_i\ge\alpha n_i$ for infinitely many $i$, contrary
to Theorem~\ref{thm:dense}.

\raggedright
\bibliographystyle{amsplain}
\bibliography{Dupuis_Wagon}
\end{document}